\documentclass[12pt,a4paper,leqno]{amsart}
\usepackage[hmargin=30mm,vmargin=32mm]{geometry}
\usepackage{mathtools,amssymb}
\usepackage[protrusion=false]{microtype}
\usepackage[hidelinks,bookmarksnumbered]{hyperref}
\hypersetup{
  pdftitle={The level sets of  right derivative of the zeta-star correspondence},
  pdfauthor={Jiangtao Li and Hang Zhao},
  pdfsubject={Multiple zeta-star values, Markov chains, Hausdorff dimension},
  pdfkeywords={zeta-star correspondence, entropy, Bernoulli convolutions}}
\makeatletter
\def\@makefntext{\noindent\@makefnmark}
\def\@setkeywords{{\itshape Keywords:}\space\@keywords\@addpunct.}
\renewenvironment{proof}[1][\proofname]{%
  \par\pushQED{\qed}\normalfont
  \topsep6\p@\@plus6\p@\relax
  \trivlist\item[\hskip\labelsep\bfseries #1\@addpunct{:}]\ignorespaces
}{\popQED\endtrivlist\@endpefalse}
\makeatother
\allowdisplaybreaks[1]
\numberwithin{equation}{section}
\newtheorem{theorem}{Theorem}[section]

\newtheorem{lemma}[theorem]{Lemma}

\title[Fibers of the zeta-star derivative]
  {The fibers of the right
   derivative of the zeta-star correspondence}
\author{Jiangtao Li}
\email{\href{mailto:lijiangtao@csu.edu.cn}{lijiangtao@csu.edu.cn}}
\address{Jiangtao Li, School of Mathematics and Statistics, HNP-LAMA,\newline
  Central South University, Hunan Province, China}
\author{Hang Zhao}
\email{\href{mailto:zhaoh@ynu.edu.cn}{zhaoh@ynu.edu.cn}}
\address{Hang Zhao, School of Mathematics and Statistics,\newline
  Yunnan University, Yunnan Province, China}

\begin{document}
\begin{abstract}
For~$y \in (0, \tfrac{1}{2})$, let~$K_{1} < K_{2} < \cdots$ be the
positions of the ones in the nonterminating binary expansion of~$y$.
Set~$K_{0} = 0$ and~$k_{j} = K_{j} - K_{j-1}$.
The zeta-star correspondence in binary coordinates assigns to~$y$ the
limit \[\Phi(y) = \lim_{r \to \infty}\zeta^{\star}(k_{1}, \ldots, k_{r})\]
of multiple zeta-star values.
The map~$\Phi$ is an increasing topology homeomorphism from~$[0, \tfrac{1}{2}]$
onto~$[1, +\infty]$.

Using Markov chains, we determine the Hausdorff dimension of
 $$\{y \in (0, \tfrac{1}{2}):\partial_+\Phi(y) =
v\}.$$ It is $\log_{2}\!\left(\tfrac{4}{3}\right)$ for
each~$v > 1$, and the set is empty for~$v\leq 1$. The same assertions
hold for the ordinary derivative. In the course of the proof we
obtain the dimension~$\log_{2}\!\left(\tfrac{4}{3}\right)$ for the set of all expansions of
each~$z \in (0, 2)$ in base~$\tfrac{3}{2}$, with the binary metric on the
space of expansions. The two problems are related by the terms
with last summation index~$3$ in the series for~$\partial_+\Phi$.
\end{abstract}
\maketitle

\section{Introduction}\label{sec:intro}

For an admissible
index~$\mathbf{k} = (k_{1}, \ldots, k_{r})$, i.e., $k_{j} \in \mathbb{N} = \{1, 2, \ldots\}$ and~$k_{1}
\geqslant 2$, one puts
\begin{equation}\label{eq:star}
 \zeta(\mathbf{k}) = \sum_{n_{1} > \cdots > n_{r} \geqslant 1}
 \frac{1}{n_{1}^{k_{1}}\cdots n_{r}^{k_{r}}}, \qquad
 \zeta^{\star}(\mathbf{k}) = \sum_{n_{1} \geqslant \cdots \geqslant n_{r} \geqslant 1}
 \frac{1}{n_{1}^{k_{1}}\cdots n_{r}^{k_{r}}} .
\end{equation}
We use~$\zeta(\varnothing) = \zeta^{\star}(\varnothing) = 1$. For~$r = 1$
both sums give the Riemann zeta value~$\zeta(k_{1})$. For~$r = 2$ the
diagonal~$n_{1} = n_{2}$ contributes~$\zeta(k_{1} + k_{2})$, whence, for instance,
\begin{equation*}
 \zeta^{\star}(2, 1) = \zeta(2, 1) + \zeta(3) = 2\zeta(3)
\end{equation*}
by Euler's formula. In general~$\zeta^{\star}(\mathbf{k})$ is the sum of the
multiple zeta values obtained on replacing any number of commas in~$\mathbf{k}$ by plus signs,
including the choice of no replacements.

The double sums go back to the correspondence between Euler and
Goldbach in 1742--1743, cf.~Hoffman~\cite{Hoffman}, who treated
both sums in~\eqref{eq:star} for arbitrary depth~$r$. 
Aoki and Ohno \cite[Theorem~1]{AO} proved that  the sum of multiple zeta-star values of given weight~$\operatorname{wt}(\mathbf{k}) = k_{1} + \cdots +
k_{r}$ and height~$\#\{j:k_{j} > 1\}$  can be expressed in terms
of Riemann zeta values.

There is a simple reason for considering indices of infinite depth
in the second sum of~\eqref{eq:star}. On adjoining~$k_{r + 1}$ to~$\mathbf{k}$, the part of the
new sum with~$n_{r + 1} = 1$ already gives the
whole of the old sum. Thus, writing~$\mathbf{k}\vert_{j} = (k_{1}, \ldots, k_{j})$
and~$K_{j} = k_{1} + \cdots + k_{j}$, we have~$\zeta^{\star}(\mathbf{k}\vert_{j + 1}) >
\zeta^{\star}(\mathbf{k}\vert_{j})$.
For
\begin{equation*}
 \mathbf{k} \in \mathcal{T}
 =\{(k_{j})_{j \geqslant 1} \in \mathbb{N}^{\mathbb{N}}:k_{1} \geqslant 2\}
 \setminus \{(2, 1, 1, \ldots)\}
\end{equation*}
consider the two limits
\begin{equation}\label{eq:coord}
 \beta(\mathbf{k}) = \sum_{j \geqslant 1}2^{-K_{j}}, \qquad
 \eta(\mathbf{k}) = \lim_{j \to \infty}\zeta^{\star}(\mathbf{k}\vert_{j}).
\end{equation}
The binary digits of~$\beta(\mathbf{k})$ are~$1$ at the places~$K_{j}$ and~$0$ elsewhere. In
particular~$\beta$ takes~$\mathcal{T}$ bijectively
onto~$(0, \tfrac{1}{2})$, the expansion with infinitely many ones being used
at a dyadic rational.

The first author \cite[Theorem~1.3 and Section~4]{LiTopology} and, independently,
Hirose, Murahara and Onozuka~\cite[Theorem~1.4]{HMO} proved that~$\eta$ takes~$\mathcal{T}$
bijectively onto~$(1, +\infty)$. For both
maps the smaller entry at the first place of disagreement gives
the larger image. Hence the binary parameterization \emph{zeta-star correspondence}
\begin{equation*}
 \Phi = \eta \circ \beta^{-1}\colon [0, \tfrac{1}{2}] \longrightarrow [1, +\infty]
\end{equation*}
is an increasing topology homeomorphism, with~$\Phi(0) = 1$ and~$\Phi(\tfrac{1}{2}) = +\infty$.

For a finite~$\mathbf{k}$ of depth~$r$ put~$\beta^{\mathrm{f}}(\mathbf{k}) = \sum_{j = 1}^{r}2^{-K_{j}}$.
Replacing~$2^{-K_{r}}$ by~$\sum_{l > K_{r}}2^{-l}$ gives the infinite index occurring in
\begin{equation}\label{eq:tail}
 \Phi(\beta^{\mathrm{f}}(\mathbf{k}))
 =\zeta^{\star}(k_{1}, \ldots, k_{r - 1}, k_{r} + 1, 1, 1, \ldots)
 =\zeta^{\star}(\mathbf{k}),
\end{equation}
where the last equality is~\cite[Lemma~3.4(ii)]{LiTopology}. In particular the finite star
values are dense in~$(1, +\infty)$.

For an example of a dimension problem concerning~$\eta$, fix an
integer~$p \geqslant 2$ and retain only indices with~$k_{j} \geqslant p$ for all~$j$.
The author~\cite[Theorem~1.5]{LiTopology} proved that the image of
this set under~$\eta$ has Hausdorff dimension~$\log_{2}\alpha_{p}$,
where~$1 < \alpha_{p} < 2$ and~$\alpha_{p}^{p - 1}(\alpha_{p} - 1) = 1$. See
also~\cite{LiDeform} for Cantor sets arising from rational
deformations of star values.

\subsection{The right derivative}
Write~$D(y) = \partial_+\Phi(y)$ for~$0 < y < \tfrac{1}{2}$. In the notation of
Hirose, Murahara and Onozuka~\cite{HMO}, $Z^\star(x) = \Phi(x/2)$,
so~$D(y) = 2\partial_+Z^\star(2y)$. We use their derivative formulas~\cite[Theorems~4.7,
4.8 and 4.10]{HMO} in the form given in~\cite[Proposition~2.1]{LiApprox}
and~\cite[Proposition~2.2]{LiDerivative}. At a dyadic rational  $\beta^f(\bf k)$ for ${\bf k}=(k_1,\cdots,k_r)$,  it is
now the \emph{terminating} expansion which enters the formula, namely
\begin{equation}\label{eq:finite}
 \begin{aligned}
 D(\beta^{\mathrm{f}}(\mathbf{k}))
 &=2^{K_{r}}\left(\zeta^{\star}(\mathbf{k}) - \zeta^{\star}(\mathbf{k}\vert_{r - 1})\right)\\
 &=\sum_{n_{1} \geqslant \cdots \geqslant n_{r} \geqslant 2}
 \prod_{i = 1}^{r}(2/n_{i})^{k_{i}}.
 \end{aligned}
\end{equation}
Here~$\mathbf{k}\vert_{0} = \varnothing$ and the subtraction cancels just the
summands with~$n_{r} = 1$. At a non-dyadic~$y = \beta(\mathbf{k})$ one has
\begin{equation*}
 \Phi'(y) = D(y) = \lim_{r \to +\infty}D(\beta^{\mathrm{f}}(\mathbf{k}\vert_{r}))
 =\lim_{r \to +\infty}
 \frac{\Phi(y) - \zeta^{\star}(\mathbf{k}\vert_{r})}{y - \beta^{\mathrm{f}}(\mathbf{k}\vert_{r})} ,
\end{equation*}
the last equality following from~\eqref{eq:tail} and
differentiability at~$y$.

In the sum~\eqref{eq:finite} the string~$(2, \ldots, 2)$ contributes~$1$. Every other
string has a unique expression~$(n_{1}, \ldots, n_{j}, 2, \ldots, 2)$ with~$n_{j}
\geqslant 3$. The factors
following~$n_{j}$ are all equal to~$1$. Thus, if~$K_{1}, K_{2}, \ldots$
are the places of the ones in~$y$, $K_{0} = 0$, $k_{j} = K_{j} - K_{j - 1}$
and~$r_{y}$ is the number of ones, then
\begin{equation}\label{eq:D}
 D(y) = 1 + \sum_{j = 1}^{r_{y}}
 \ \sum_{n_{1} \geqslant \cdots \geqslant n_{j} \geqslant 3}
 \prod_{i = 1}^{j} (2/n_{i})^{k_{i}}.
\end{equation}
For~$r_{y} = +\infty$ this follows by monotone convergence. 
To recover
the example at the beginning, take~$y = 0.010101\ldots$ in base~$2$.
All the~$k_{j}$ are~$2$. Summing first over the multiplicity of
each~$m \geqslant 3$ gives
\begin{equation*}
 D(\tfrac{1}{3}) = \prod_{m = 3}^{\infty}(1 - 4/m^{2})^{-1}
 =\lim_{N \to \infty}\frac{6N(N - 1)}{(N + 1)(N + 2)} = 6 .
\end{equation*}

At~$y = \tfrac{1}{3}$ the zeta-star correspondence has derivative~$6$
\cite[Proposition~7.1]{LiDerivative}. How many other points have
the same derivative? One may ask, more generally, for the Hausdorff dimension of the set on
which the right derivative takes a prescribed value~$v$. 

The  first author  \cite[Theorems~1.1--1.4]{LiDerivative} proved that~$D$ is right-continuous, that its discontinuities are precisely
the dyadic rationals in~$(0, \tfrac{1}{2})$ and that
\begin{equation*}
 \dim_{\mathrm{H}}\Gamma_{D} = \log_{2}(\tfrac{8}{3}), \qquad
 \Gamma_{D} = \{(y, D(y)):0 < y < \tfrac{1}{2}\}.
\end{equation*}
The first author also determined the pointwise H\"older spectrum of~$D$. The
question in~\cite[Section~7.3]{LiDerivative} concerns the horizontal
sections of~$\Gamma_{D}$. By slicing, their dimension is at most~$\log_{2}(\tfrac{8}{3})
- 1 = \log_{2}\!\left(\tfrac{4}{3}\right)$ at almost every height. We obtain
equality at every height in the range.

\begin{theorem}\label{thm:main}
The range of~$D$ on~$(0, \tfrac{1}{2})$ is~$(1, +\infty)$. For every~$v > 1$, the set \[
 F_{v} = \{y \in (0, \tfrac{1}{2}):\partial_+\Phi(y) = v\}\]
 satisfies
\begin{equation*}
 \dim_{\mathrm{H}} F_{v} = \log_{2}\!\left(\tfrac{4}{3}\right).
\end{equation*}
The set of~$y \in (0, \tfrac{1}{2})$ at which~$\Phi'(y)$ exists and equals~$v$
has the same Hausdorff dimension.
\end{theorem}

Only dyadic points can be lost on passing to the ordinary derivative,
so the last assertion follows also by countability. In particular,
deleting~$\tfrac{1}{3}$ itself from~$F_{6}$ leaves a set of
dimension~$\log_{2}\!\left(\tfrac{4}{3}\right)$.

\subsection{Expansions in base \texorpdfstring{$3/2$}{3/2}}
If in~\eqref{eq:D} we keep only~$n_{1} = \cdots = n_{j} = 3$ in each
inner sum, the part following~$1$ becomes~$\sum_{j}(\tfrac{2}{3})^{K_{j}}$. This is the
value of the digit string of~$y$ read in base~$\tfrac{3}{2}$. It is convenient to divide
this value
by~$2$ so that both readings of a string belong to~$[0, 1]$.
Put
\begin{equation*}
 \Sigma = \{0, 1\}^{\mathbb{N}}, \qquad
 \lambda = \frac{2}{3}, \qquad \chi = \log_{2}\!\left(\tfrac{3}{2}\right), \qquad
 s= \log_{2}\!\left(\tfrac{4}{3}\right).
\end{equation*}
For~$\omega \in \Sigma$ write
\begin{equation}\label{eq:X}
 \pi(\omega) = \sum_{j \geqslant 1}2^{-j}\omega_{j}, \qquad
 X(\omega) = \frac{1}{3}\sum_{j \geqslant 1}\lambda^{j - 1}\omega_{j}
 =\frac{1}{2}\sum_{j \geqslant 1}\frac{\omega_{j}}{(\tfrac{3}{2})^{j}}.
\end{equation}
There is no restriction on the tail of~$\omega$ in the next theorem.

\begin{theorem}\label{thm:model}
For every~$x \in I = (0, 1)$ the set
\begin{equation*}
 E_{x} = \{\pi(\omega):X(\omega) = x\}
\end{equation*}
has Hausdorff dimension~$s$.
\end{theorem}

Equivalently, the set of expansions of~$2x$ in base~$\tfrac{3}{2}$ has
dimension~$s$ in the binary metric. Indeed, $\pi$ maps a cylinder
of length~$n$ onto a dyadic interval of length~$2^{-n}$, and an
interval of length at most~$2^{-n}$ meets at most three such
dyadic intervals. These two observations allow one to pass from
either cover to the other.

For~$1 < \beta < (1 + \sqrt5)/2$ the number of prefixes of expansions
in base~$\beta$ grows exponentially at each interior point
(Feng and Sidorov~\cite{FS}). The uniform dimension bound of
Baker~\cite[Theorem~1.4 and Table~2]{Baker} gives~$\tfrac{1}{5}$ as a lower
bound when~$\beta = \tfrac{3}{2}$. Kempton~\cite[Theorem~4.1]{Kempton}
proved that, for each fixed~$\beta \in (1, 2)$, the set of
$\beta$-expansions of~$x$ has positive
$\log_{2}(2/\beta)$-dimensional Hausdorff measure for Lebesgue almost
every~$x \in [0, 1/(\beta - 1)]$ if and only if the corresponding
Bernoulli convolution is absolutely continuous with an essentially
bounded density. The result on densities we use is the~$L^{2}$ estimate
at~$\tfrac{2}{3}$ in Banthia's preprint~\cite{Banthia}.

To account for the number~$\tfrac{4}{3}$, denote by~$J_{u}$ the interval of
possible values of~$X$ after specifying a prefix~$u$ of length~$n$.
Then
\begin{equation*}
 \int_{0}^{1}\#\{u:\left\vert u\right\vert = n, \ x \in J_{u}\}\,dx
 =\sum_{\left\vert u\right\vert = n}|J_{u}|=2^{n}\lambda^{n} = (\tfrac{4}{3})^{n}.
\end{equation*}
The difficulty with using this calculation for a lower bound is
twofold. The count is an average over~$x$, and at a given~$x$
the admissible prefixes may have quite different numbers of
extensions.  To be precise, if~$x<\lambda^{k-1}/3$, all the first~$k$ digits
in~\eqref{eq:X} are zero. We shall restrict~$x$ to~$[1/15,14/15]$
and count the prefixes~$u$ of~$x=X(u\omega)$ for which~$X(\omega)$ lies
in~$[1/10,9/10]$. The difference~$1/10-1/15=1/30$ will allow us
to make the same count for~\eqref{eq:D}.

\section{Counting returns}\label{sec:counts}

For a digit $i=0,1$  denote by \[f_i(x)=(2x+i)/3,\quad H_i=f_i^{-1}.\]
If $u=u_1\cdots u_n$, then~$X(u\omega)=f_u(X(\omega))$, where
$f_u=f_{u_1}\circ\cdots\circ f_{u_n}$. Write~$H_u=f_u^{-1}$ and put
\begin{equation*}
 J=\left[\frac{1}{10},\frac{9}{10}\right],\qquad K=\left[\frac{1}{15},\frac{14}{15}\right],\qquad L=\left[-\frac{1}{4},\frac{5}{4}\right].
\end{equation*}

The purpose of this section is to establish the uniform counting
estimates needed in the proofs of both theorems. We briefly outline
the proof of Lemma~\ref{lem:counts}. By comparing the number of
prefixes with the local mass of the Bernoulli convolution at
scale~$\lambda^n$, we obtain the upper bound everywhere and the
lower bound almost everywhere. The main difficulty is to obtain
the lower bound simultaneously for all~$x\in K$ at arbitrarily
large lengths~$n$. The key idea is to choose a word~$u$ such
that~$H_u(Z)\in J$ for a randomly chosen point~$Z$ near~$x$,
and then apply~$H_u$ to~$x$ itself. The gap between~$J$ and the
boundary of~$K$ ensures that~$H_u(x)\in K$, allowing us to
iterate this procedure and construct a Markov chain on~$K$.
If the uniform lower bound failed for all sufficiently large~$n$,
an entropy argument would yield stationary laws under which
the probability that~$Z$ belongs to the exceptional set remains
bounded away from zero, although the Lebesgue measure of this
set tends to zero. We rule this out by combining the dimension
formulas of Feng and Hu~\cite{FH} and of Jordan and
Rapaport~\cite{JR} with an estimate for mutual information.

\begin{lemma}\label{lem:counts}
Let~$Tg=g\circ H_0+g\circ H_1$. For~$0<t<s<b$ there are arbitrarily
large~$n$ for which
\begin{equation}\label{eq:counts}
 2^{nt}\leqslant T^n\mathbf{1}_J(x)\quad(x\in K),\qquad
 T^n\mathbf{1}_L(x)\leqslant2^{nb}\quad(x\in\mathbb{R}).
\end{equation}
\end{lemma}

\begin{proof}
$(i)$ Write~$d_n=T^n\mathbf{1}_J$. Thus~$d_n(x)$ counts the words of length~$n$
with~$H_u(x)\in J$. Since~$f_0(L)\cap f_1(L)=[1/6,5/6]\subset J$
and~$J\subset K\subset f_0(J)\cup f_1(J)$, we have
\begin{equation*}
 T\mathbf{1}_L\leqslant\mathbf{1}_L+\mathbf{1}_J,
 \qquad T\mathbf{1}_J\geqslant\mathbf{1}_J.
\end{equation*}
Indeed, since~$H_i=f_i^{-1}$, we have~$H_i(x)\in A$ if and only
if~$x\in f_i(A)$. Hence for any~$A\subseteq\mathbb{R}$,
\begin{equation*}
 T\mathbf{1}_A
 =\mathbf{1}_{f_0(A)}+\mathbf{1}_{f_1(A)}
 =\mathbf{1}_{f_0(A)\cup f_1(A)}
  +\mathbf{1}_{f_0(A)\cap f_1(A)}.
\end{equation*}
For~$A=L$, the union is~$[-1/6,7/6]\subset L$ and the intersection
is~$[1/6,5/6]\subset J$, which gives the first inequality.
For~$A=J$, the union is~$K\supset J$, which gives the second.

Since~$T$ is linear and preserves pointwise inequalities, applying
$T^j$ to both inequalities gives, for every integer~$j\geqslant0$,
\begin{equation*}
 T^{j+1}\mathbf{1}_L-T^j\mathbf{1}_L
 \leqslant T^j\mathbf{1}_J=d_j,
 \qquad d_{j+1}\geqslant d_j,
\end{equation*}
where~$T^0$ is the identity and~$d_0=\mathbf{1}_J$.
Summing the first inequality over~$j=0,\ldots,n-1$ gives
\begin{equation*}
 T^n\mathbf{1}_L-\mathbf{1}_L
 =\sum_{j=0}^{n-1}\bigl(T^{j+1}\mathbf{1}_L-T^j\mathbf{1}_L\bigr)
 \leqslant\sum_{j=0}^{n-1}d_j.
\end{equation*}
The second inequality shows that~$d_j\leqslant d_n$ whenever
$0\leqslant j<n$. Hence
\begin{equation*}
 T^n\mathbf{1}_L
 \leqslant\mathbf{1}_L+\sum_{j=0}^{n-1}d_j
 \leqslant\mathbf{1}_L+nd_n
 \leqslant1+nd_n.
\end{equation*}

Fix a word~$u=u_1\cdots u_n$ and a sequence~$\omega\in\Sigma$.
Since~$f_i(t)=\lambda t+i/3$, the composition
$f_u=f_{u_1}\circ\cdots\circ f_{u_n}$ has slope~$\lambda^n=\rho$.
More explicitly, each digit~$u_j$ contributes~$u_j/3$ multiplied
by the slopes of the~$j-1$ outer maps. Thus
\begin{equation*}
 f_u(t)=a_u+\rho t,\qquad
 a_u=\frac{1}{3}\sum_{j=1}^n\lambda^{j-1}u_j.
\end{equation*}
In~$u\omega$, the digit~$\omega_k$ occurs in position~$n+k$.
Splitting the series in~\eqref{eq:X} after the first~$n$ digits gives
\begin{align*}
 X(u\omega)
 &=a_u+\frac{1}{3}\sum_{k\geqslant1}\lambda^{n+k-1}\omega_k\\
 &=a_u+\lambda^n X(\omega)=a_u+\rho X(\omega).
\end{align*}
On the other hand, since~$H_u=f_u^{-1}$, we have
$x=f_u(H_u(x))=a_u+\rho H_u(x)$ for every~$x\in\mathbb{R}$.
Subtracting, we obtain
\begin{align*}
 x-X(u\omega)
 &=\rho\bigl(H_u(x)-X(\omega)\bigr).
\end{align*}
Since~$X(\omega)\in[0,1]$ and~$L=[-1/4,5/4]$, it follows that
\begin{equation*}
 |x-X(u\omega)|\leqslant\rho/4
 \quad\Rightarrow\quad H_u(x)\in L
 \quad\Rightarrow\quad |x-X(u\omega)|\leqslant 2\rho.
\end{equation*}
For the second implication, observe that
$H_u(x)\in L=[-1/4,5/4]$ and $X(\omega)\in[0,1]$ imply
\begin{equation*}
 -\frac{5}{4}
 =-\frac{1}{4}-1
 \leqslant H_u(x)-X(\omega)
 \leqslant\frac{5}{4}.
\end{equation*}
Consequently, by the preceding identity, we have
\begin{equation*}
 |x-X(u\omega)|
 =\rho|H_u(x)-X(\omega)|
 \leqslant\frac{5}{4}\rho
 \leqslant2\rho,
\end{equation*}
which proves the second implication.

We now derive the corresponding two-sided estimate for
$T^n\mathbf{1}_L(x)$. Let~$\mathbb{P}$ denote the Bernoulli
product measure on~$\Sigma=\{0,1\}^{\mathbb{N}}$ under which
the digits are independent and take the values~$0$ and~$1$
with equal probability. Denote by $\mu$ is the distribution
of $X$ with respect to $\mathbb{P}$, that is,
\begin{equation*}
 \mu(A)=\mathbb{P}\{\omega\in\Sigma:X(\omega)\in A\}
\end{equation*}
for every Borel set~$A\subseteq\mathbb{R}$.

Fix~$x\in\mathbb{R}$. By the preceding two implications,
for every word~$u\in\{0,1\}^n$ and every~$\omega\in\Sigma$,
we have
\begin{equation*}
 \mathbf{1}_{[x-\rho/4,x+\rho/4]}(X(u\omega))
 \leqslant \mathbf{1}_L(H_u(x))
 \leqslant \mathbf{1}_{[x-2\rho,x+2\rho]}(X(u\omega)).
\end{equation*}
Integrating these inequalities with respect to~$\mathbb{P}$
over the tail~$\omega$ and observing that~$H_u(x)$ is
independent of~$\omega$, we obtain
\begin{align*}
 &\mathbb{P}\{\omega\in\Sigma:
     |x-X(u\omega)|\leqslant\rho/4\}\\
 &\qquad\leqslant \mathbf{1}_L(H_u(x))\\
 &\qquad\leqslant \mathbb{P}\{\omega\in\Sigma:
     |x-X(u\omega)|\leqslant2\rho\}.
\end{align*}
Summing over all words~$u$ of length~$n$ gives
\begin{align*}
 &\sum_{|u|=n}\mathbb{P}\{\omega\in\Sigma:
     |x-X(u\omega)|\leqslant\rho/4\}\\
 &\qquad\leqslant
   \sum_{|u|=n}\mathbf{1}_L(H_u(x))\\
 &\qquad\leqslant
   \sum_{|u|=n}\mathbb{P}\{\omega\in\Sigma:
     |x-X(u\omega)|\leqslant2\rho\}.
\end{align*}

To evaluate the two outer sums, let~$\eta\in\Sigma$ be a
random sequence with distribution~$\mathbb{P}$ and write
$\eta=U\omega$, where~$U=\eta_1\cdots\eta_n$ is its prefix
of length~$n$ and~$\omega=(\eta_{n+1},\eta_{n+2},\ldots)$
is the remaining tail. By the independence of the digits,
$U$ and~$\omega$ are independent, the tail~$\omega$ has
distribution~$\mathbb{P}$, and
\begin{equation*}
 \mathbb{P}\{U=u\}=2^{-n}
 \qquad\text{for every }u\in\{0,1\}^n.
\end{equation*}
Consequently, by conditioning on the first~$n$ digits,
for every~$r>0$ we have
\begin{align*}
 \mu([x-r,x+r])
 &=\mathbb{P}\{|x-X(\eta)|\leqslant r\}\\
 &=\sum_{|u|=n}\mathbb{P}\{U=u\}
   \mathbb{P}\{|x-X(\eta)|\leqslant r\mid U=u\}\\
 &=2^{-n}\sum_{|u|=n}
   \mathbb{P}\{|x-X(u\omega)|\leqslant r\}.
\end{align*}
It follows that
\begin{equation*}
 \sum_{|u|=n}
 \mathbb{P}\{|x-X(u\omega)|\leqslant r\}
 =2^n\mu([x-r,x+r]).
\end{equation*}

On the other hand, by the definition of~$T$ and the identity
\begin{equation*}
 H_u=(f_{u_1}\circ\cdots\circ f_{u_n})^{-1}
 =H_{u_n}\circ\cdots\circ H_{u_1},
\end{equation*}
successive applications of~$T$ yield
\begin{align*}
 T^n\mathbf{1}_L(x)
 &=\sum_{u_1,\ldots,u_n\in\{0,1\}}
   \mathbf{1}_L\bigl(
   H_{u_n}\circ\cdots\circ H_{u_1}(x)\bigr)\\
 &=\sum_{|u|=n}\mathbf{1}_L(H_u(x)).
\end{align*}

Combining these identities with the preceding inequalities
and taking~$r=\rho/4$ and~$r=2\rho$, respectively, we conclude
that
\begin{equation*}
 2^n\mu([x-\rho/4,x+\rho/4])
 \leqslant T^n\mathbf{1}_L(x)
 \leqslant 2^n\mu([x-2\rho,x+2\rho]).
\end{equation*}

The integers~$3^nf_u(0)=\sum_{j=1}^nu_j2^{j-1}3^{n-j}$ are
pairwise distinct (reduce modulo~$2^j$ at the first difference~$j$).
Hence the separation is at least~$3^{-n}$ and the right member is
$O_\alpha(2^n\rho^\alpha)$ for every~$0<\alpha<1$ by
Shmerkin~\cite[Theorem~6.2]{Sh}. This proves the {\bf  upper estimate}
for all large~$n$, since~$s=1-\chi$.

$(ii)$ By \cite{Banthia}, $3X$ has a density.  It follows by rescaling that~$\mu$, the law of~$X$, also has
a density. Choose a nonnegative version~$g=d\mu/dx$ that vanishes
outside~$[0,1]$, and put~$A=\{x\in\mathbb{R}:g(x)>0\}$.
Conditioning on the first~$n$ digits and using
$X(v\omega)=f_v(X(\omega))$, we obtain, for every Borel
set~$B\subseteq\mathbb{R}$,
\begin{align*}
 \int_B g(x)\,dx
 &=2^{-n}\sum_{|v|=n}\mu(H_v(B))\\
 &=2^{-n}\sum_{|v|=n}\int_{H_v(B)}g(t)\,dt\\
 &=\frac{1}{2^n\rho}\int_B\sum_{|v|=n}g(H_v(x))\,dx,
\end{align*}
where in the last step we used~$x=f_v(t)=a_v+\rho t$.
Since~$B$ is arbitrary, there is a Lebesgue null set~$N_n$
such that, for every~$x\notin N_n$ and every word~$u$ of
length~$n$,
\begin{equation*}
 g(x)=\frac{1}{2^n\rho}\sum_{|v|=n}g(H_v(x))
 \geqslant\frac{1}{2^n\rho}g(H_u(x)).
\end{equation*}
If~$x\in f_u(A)\setminus N_n$, then~$H_u(x)\in A$, so the
right-hand side is strictly positive. Hence~$x\in A$, and
therefore~$|f_u(A)\setminus A|=0$.

Since~$A\subseteq[0,1]$ and~$J_u=f_u([0,1])$, we have
$f_u(A)\subseteq J_u$. Consequently,
\begin{equation*}
 |A\cap J_u|
 \geqslant |A\cap f_u(A)|
 =|f_u(A)|
 =\rho|A|
 =|J_u||A|.
\end{equation*}
Moreover, $|A|>0$ since~$\int_A g(x)\,dx=1$.
Thus~$A$ occupies at least the proportion~$|A|>0$
of each~$J_u$.

Since~$f_0([0,1])\cup f_1([0,1])=[0,1]$, we have
$\bigcup_{|u|=n}J_u=[0,1]$ for every~$n\geqslant1$.
Suppose that~$|I\setminus A|>0$, and let~$x$ be a
Lebesgue density point of~$I\setminus A$. Then
\begin{equation*}
 \lim_{r\downarrow0}
 \frac{|A\cap[x-r,x+r]|}{2r}=0.
\end{equation*}
On the other hand, for each~$n\geqslant1$ there is a word~$u$
of length~$n$ such that~$x\in J_u$. Putting~$r_n=\lambda^n$,
we have~$|J_u|=r_n$ and hence
$J_u\subseteq[x-r_n,x+r_n]$. It follows that
\begin{equation*}
 \frac{|A\cap[x-r_n,x+r_n]|}{2r_n}
 \geqslant\frac{|A\cap J_u|}{2|J_u|}
 \geqslant\frac{|A|}{2}>0,
\end{equation*}
a contradiction since~$r_n\to0$. Consequently,
$|I\setminus A|=0$.

It follows that $0<g(x)<+\infty$ for almost every $x\in I$.
Since $\rho=\lambda^n\to0$, the Lebesgue differentiation
theorem gives
\begin{equation*}
 \frac{2}{\rho}\mu([x-\rho/4,x+\rho/4])
 =\frac{2}{\rho}
  \int_{x-\rho/4}^{x+\rho/4}g(y)\,dy
 \rightarrow g(x)
\end{equation*}
for almost every~$x\in I$. Recalling that
$2^n\rho=2^{ns}$ and using the
positivity of~$g(x)$, we conclude that
\begin{equation*}
 2^n\mu([x-\rho/4,x+\rho/4])
 \sim \frac{2^{ns}}{2}\,g(x)
 \qquad(n\to+\infty)
\end{equation*}
for almost every~$x\in I$.

Fix~$r$ with~$t<r<s$. Recalling that
\begin{equation*}
 2^n\mu([x-\rho/4,x+\rho/4])
 \leqslant T^n\mathbf{1}_L(x)
 \leqslant 1+nd_n(x),
\end{equation*}
we deduce from the preceding asymptotic formula that
\begin{equation*}
 \liminf_{n\to\infty}\frac{nd_n(x)}{2^{ns}}
 \geqslant\frac{g(x)}{2}>0
\end{equation*}
for almost every~$x\in I$. Since~$r<s$, we have
$n2^{-n(s-r)}\to0$. It follows that, for almost every~$x\in I$,
\begin{equation*}
 d_n(x)\geqslant2^{nr}
\end{equation*}
for all sufficiently large~$n$, depending on~$x$.
Thus, setting $E_n=\{x\in I:d_n(x)<2^{nr}\}$, we have
$\mathbf{1}_{E_n}\to0$ almost everywhere on~$I$.
As~$|I|=1$, the dominated convergence theorem yields
\begin{equation}\label{eq:small}
 |E_n|=\int_I\mathbf{1}_{E_n}(x)\,dx\rightarrow0.
\end{equation}

How does~\eqref{eq:small} help us with a prescribed $x$? It tells
us nothing about $d_n(x)$ itself. We shall count at a neighbouring
point. For~$m\geqslant7$ and~$x\in K$ put
\begin{equation*}
 V_x=[x-\lambda^m/30,x+\lambda^m/30]\subset[1/20,19/20].
\end{equation*}

We claim that~$d_m(y)\geqslant2$ for every~$y\in V_x$.
Observe that
\begin{equation*}
 f_0(J)\cap f_1(J)=\left[\frac{2}{5},\frac{3}{5}\right].
\end{equation*}
We first show that every~$y\in V_x$ can be mapped into
this interval in at most six steps. If~$y<2/5$, let~$k$
be the least positive integer such that
$(3/2)^k y\geqslant2/5$. Since~$y\geqslant1/20$ and
$(3/2)^6/20=729/1280>2/5$, we have~$k\leqslant6$.
By the minimality of~$k$,
\begin{equation*}
 \frac25\leqslant H_0^k(y)
 =\left(\frac32\right)^k y
 <\frac32\cdot\frac25=\frac35.
\end{equation*}
For~$y>3/5$, the same conclusion follows by applying
the preceding argument to~$1-y$ and observing that
$$H_1^k(y)=1-H_0^k(1-y).$$  If $y\in[2/5,3/5]$,
we simply take $k=0$.

Once in~$f_0(J)\cap f_1(J)$, either choice of the next
digit takes the point into~$J$. Moreover, since
$J\subseteq f_0(J)\cup f_1(J)$, each of the resulting
two words can be extended by arbitrarily many digits
while keeping the successive images in~$J$.
As~$k+1\leqslant7\leqslant m$, this gives at least two
distinct words of length~$m$ whose images of~$y$ under
the corresponding inverse maps belong to~$J$.
Hence~$d_m(y)\geqslant2$.

Fix~$x\in K$ and choose~$Z$ uniformly on~$V_x$.
Conditionally on~$Z=z$, choose~$U$ uniformly from the set
\begin{equation*}
 \mathcal{W}_m(z)
 =\{u\in\{0,1\}^m:H_u(z)\in J\},
\end{equation*}
which has cardinality~$d_m(z)\geqslant2$. In other words,
\begin{equation*}
 \mathbb{P}_x(U=u\mid Z=z)
 =\frac{\mathbf{1}_J(H_u(z))}{d_m(z)}
 \qquad (u\in\{0,1\}^m).
\end{equation*}
Although~$U$ is chosen according to the neighbouring point~$Z$,
we can apply the corresponding inverse map at~$x$ itself.
Indeed, since~$H_u$ is affine with slope~$\lambda^{-m}$
for every word~$u$ of length~$m$, we have
\begin{equation*}
 |H_U(x)-H_U(Z)|
 =\lambda^{-m}|x-Z|
 \leqslant\lambda^{-m}\frac{\lambda^m}{30}
 =\frac{1}{30}.
\end{equation*}
As~$H_U(Z)\in J$ by construction, it follows that
\begin{equation*}
 H_U(x)\in J+[-1/30,1/30]=K.
\end{equation*}

Let~$P$ be the Markov transition kernel on~$K$ given by
\begin{equation*}
 P(x,B)=\mathbb{P}_x\{H_U(x)\in B\}
 \qquad\text{for every Borel set }B\subseteq K,
\end{equation*}
where~$\mathbb{P}_x$ denotes the law of the random choices
starting from~$x$. For each word~$u$ of length~$m$, write
$p_u(x)=\mathbb{P}_x(U=u)$. Conditioning on~$Z$ gives
\begin{equation*}
 p_u(x)=\frac{1}{\ell}\int_{V_x}q_u(z)\,dz,
 \qquad
 q_u(z)=\frac{\mathbf{1}_J(H_u(z))}{d_m(z)},
 \qquad \ell=|V_x|=\frac{\lambda^m}{15}.
\end{equation*}
Since~$d_m(z)\geqslant2$ on~$\bigcup_{x\in K}V_x$, we have
$0\leqslant q_u(z)\leqslant1/2$ there. Thus, for~$x,x'\in K$,
\begin{equation*}
 |p_u(x)-p_u(x')|
 \leqslant\frac{|V_x\mathbin{\triangle}V_{x'}|}{2\ell}
 \leqslant\frac{|x-x'|}{\ell},
\end{equation*}
where~$\triangle$ denotes symmetric difference. Hence each~$p_u$
is Lipschitz continuous on~$K$.

For $g\in C(K)$, extend $g$ continuously to $\mathbb{R}$ by
keeping it constant beyond each endpoint of $K$, and denote
the extension by $\widetilde g$. Fix $x\in K$. Recall that
$P(x,\cdot)$ is the law of $H_U(x)$ under $\mathbb{P}_x$ and
that~$H_U(x)\in K$ almost surely. On the event~$\{U=u\}$,
we have~$H_U(x)=H_u(x)$. Hence
\begin{equation*}
 \widetilde g(H_U(x))
 =\sum_{|u|=m}\mathbf{1}_{\{U=u\}}\,\widetilde g(H_u(x)).
\end{equation*}
Since~$\widetilde g=g$ on~$K$, taking expectations gives
\begin{align*}
 (Pg)(x)&:=\int_K g(y)\,P(x,dy)
 =\mathbb{E}_x\!\left[\widetilde g(H_U(x))\right]\\
 &=\sum_{|u|=m}\mathbb{P}_x(U=u)\,\widetilde g(H_u(x))\\
 &=\sum_{|u|=m}p_u(x)\,\widetilde g(H_u(x)).
\end{align*}
If~$H_u(x)\notin K$, then~$\{U=u\}\subseteq\{H_U(x)\notin K\}$,
so~$p_u(x)=0$. Thus the extension makes every term well defined
without affecting the sum. Since each~$p_u$ and~$H_u$ is
continuous and the sum is finite, we obtain~$Pg\in C(K)$.

Finally, let~$e(x)$ denote the entropy of~$U$ under~$\mathbb{P}_x$,
\begin{equation*}
 e(x)=-\sum_{|u|=m}p_u(x)\mathrm{log}_2\, p_u(x),
\end{equation*}
where all logarithms are to base~$2$ and~$0\log0=0$.
Since~$p\mapsto-p\log p$ is continuous on~$[0,1]$ with this
convention, we also have~$e\in C(K)$.

It remains to prove the lower estimate in~\eqref{eq:counts} for
arbitrarily large~$n$. Suppose, to the contrary, that for every
sufficiently large~$n$ there is some~$x\in K$ with~$d_n(x)<2^{nt}$.
Fix an arbitrary integer~$m\geqslant7$. We shall show that this
assumption forces~$|E_m|$ to be bounded below by a positive constant
independent of~$m$, contradicting~\eqref{eq:small}.

\medskip
\noindent{\bf{Step 1. }}
Starting at~$X_0=x\in K$, repeat the random construction above.
At step~$j$, given~$X_{j-1}$, choose~$Z_j$ uniformly on~$V_{X_{j-1}}$,
then choose~$U_j$ uniformly from~$\mathcal W_m(Z_j)$ and put
\[
 X_j=H_{U_j}(X_{j-1}).
\]
Each step uses fresh randomness. Thus~$(X_j)$ is a Markov chain
with transition kernel~$P$, and every~$X_j$ belongs to~$K$.

For each sufficiently large~$k$, choose~$x_k\in K$ such that
\[
 d_{km+1}(x_k)<2^{(km+1)t}.
\]
Start the chain at~$X_0=x_k$. Every possible string of~$k$ words
gives~$X_k=H_{U_1\cdots U_k}(x_k)\in K$. Since
$K=f_0(J)\cup f_1(J)$, we can append a digit~$i$ with
$H_i(X_k)\in J$. Distinct strings have distinct prefixes of
length~$km$, so their extensions are distinct words counted
by~$d_{km+1}(x_k)$.

For each~$\mathbf{u}=(u_1,\ldots,u_k)\in(\{0,1\}^m)^k$, put
\[
 p_k(\mathbf{u})
 :=\mathbb{P}_{x_k}(U_1=u_1,\ldots,U_k=u_k),
\]
and let~$\mathcal{S}_k=\{\mathbf{u}:p_k(\mathbf{u})>0\}$ be the
support of this joint distribution. By the preceding argument,
we can choose one admissible final digit for each~$\mathbf{u}\in
\mathcal{S}_k$. Since the first~$km$ digits of the extended word
determine all~$k$ blocks, this gives an injection of~$\mathcal{S}_k$
into the set of words counted by~$d_{km+1}(x_k)$. Hence
\[
 \#\mathcal{S}_k\leqslant d_{km+1}(x_k).
\]

We write~$H_{x_k}(U_1,\ldots,U_k)$ for the joint Shannon entropy
of~$(U_1,\ldots,U_k)$ under~$\mathbb{P}_{x_k}$, where the
subscript~$x_k$ indicates that the chain starts at~$X_0=x_k$.
Explicitly,
\[
 H_{x_k}(U_1,\ldots,U_k)
 :=-\sum_{\mathbf{u}\in\mathcal{S}_k}
 p_k(\mathbf{u})\log_2 p_k(\mathbf{u}).
\]
Since the weights~$p_k(\mathbf{u})$ on~$\mathcal{S}_k$ are positive
and sum to one, Jensen's inequality for the concave function
$\log_2$ gives
\begin{align*}
 H_{x_k}(U_1,\ldots,U_k)
 &=\sum_{\mathbf{u}\in\mathcal{S}_k}
 p_k(\mathbf{u})\log_2\frac{1}{p_k(\mathbf{u})}\\
 &\leqslant\log_2\!\left(
 \sum_{\mathbf{u}\in\mathcal{S}_k}
 p_k(\mathbf{u})\frac{1}{p_k(\mathbf{u})}\right)
 =\log_2\#\mathcal{S}_k.
\end{align*}
Combining this bound with the estimate for~$\#\mathcal{S}_k$
and the choice of~$x_k$, we obtain
\[
 H_{x_k}(U_1,\ldots,U_k)
 \leqslant\log_2 d_{km+1}(x_k)
 <(km+1)t.
\]

On the other hand, we can compute the joint entropy by conditioning
on successive prefixes. Fix~$0\leqslant j<k$. For each
$\mathbf{v}=(v_1,\ldots,v_j)\in(\{0,1\}^m)^j$, put
\[
 A_{\mathbf{v}}=\{U_1=v_1,\ldots,U_j=v_j\},\qquad
 a(\mathbf{v})=\mathbb{P}_{x_k}(A_{\mathbf{v}}).
\]
For~$a(\mathbf{v})>0$ and~$u\in\{0,1\}^m$, put
\[
 r_u(\mathbf{v})
 :=\mathbb{P}_{x_k}(U_{j+1}=u\mid A_{\mathbf{v}})
 =\frac{\mathbb{P}_{x_k}(A_{\mathbf{v}}\cap\{U_{j+1}=u\})}
        {a(\mathbf{v})}.
\]
The conditional Shannon entropy of~$U_{j+1}$ given~$U_1,\ldots,U_j$
is the average of the entropies of these conditional distributions,
\[
 H_{x_k}(U_{j+1}\mid U_1,\ldots,U_j)
 :=-\sum_{\mathbf{v}:\,a(\mathbf{v})>0}a(\mathbf{v})
     \sum_{|u|=m}r_u(\mathbf{v})\log_2 r_u(\mathbf{v}),
\]
where~$0\log_2 0=0$. For~$j=0$, the only prefix is~$\varnothing$
and~$A_{\varnothing}$ is the whole sample space. Thus the conditional
entropy reduces to~$H_{x_k}(U_1)=e(x_k)$.

On~$A_{\mathbf{v}}$ we have~$X_j=y(\mathbf{v})$, where
$y(\mathbf{v})=H_{v_1\cdots v_j}(x_k)$ for~$j\geqslant1$
and~$y(\varnothing)=x_k$. Since the next step uses fresh randomness,
$r_u(\mathbf{v})=p_u(y(\mathbf{v}))$ whenever~$a(\mathbf{v})>0$.
Thus, by the definition of~$e$,
\begin{align*}
 H_{x_k}(U_{j+1}\mid U_1,\ldots,U_j)
 &=\sum_{\mathbf{v}:\,a(\mathbf{v})>0}
   a(\mathbf{v})\,e(y(\mathbf{v}))\\
 &=\mathbb{E}_{x_k}[e(X_j)].
\end{align*}
The entropy chain rule therefore gives
\begin{align*}
 H_{x_k}(U_1,\ldots,U_k)
 &=\sum_{j=0}^{k-1}H_{x_k}(U_{j+1}\mid U_1,\ldots,U_j)\\
 &=\sum_{j=0}^{k-1}\mathbb E_{x_k}e(X_j)
 =\sum_{j=0}^{k-1}(P^je)(x_k).
\end{align*}

Here~$\mathbb E_x$ denotes expectation under~$\mathbb P_x$, the law
of the chain started at~$X_0=x$. Recall that~$e(y)$ is the entropy
of the next word when the current state is~$y$. For~$g\in C(K)$
we write
\[
 (Pg)(x)=\int_K g(y)\,P(x,dy),\qquad
 P^0g=g,\qquad P^{j+1}g=P^j(Pg).
\]
To justify the last equality in the entropy formula, we show that
\[
 \mathbb E_x[g(X_j)]=(P^jg)(x)
 \qquad (x\in K,\ j\geqslant0).
\]
For~$j=0$ both sides equal~$g(x)$. Suppose the identity holds
at time~$j$ for every~$g\in C(K)$. By the Markov property,
the conditional law of~$X_{j+1}$ given~$X_j$ is~$P(X_j,\cdot)$.
Conditioning on~$X_j$ and applying the induction hypothesis
to~$Pg\in C(K)$, we obtain
\begin{align*}
 \mathbb E_x[g(X_{j+1})]
 &=\mathbb E_x\!\left[\mathbb E_x[g(X_{j+1})\mid X_j]\right]\\
 &=\mathbb E_x[(Pg)(X_j)]\\
 &=(P^j(Pg))(x)=(P^{j+1}g)(x).
\end{align*}
Taking~$g=e$ and~$x=x_k$ gives the desired equality term by term.
Equivalently, writing~$\delta_{x_k}P^j$ for the law of~$X_j$
when the initial distribution is the point mass~$\delta_{x_k}$,
we have
\[
 (P^je)(x_k)=\int_K e(y)\,(\delta_{x_k}P^j)(dy).
\]

Let~$\nu_k$ be the average of the first~$k$ state distributions.
Then
\[
 \nu_k=\frac1k\sum_{j=0}^{k-1}\delta_{x_k}P^j,
 \qquad
 \int_K e\,d\nu_k\leqslant mt+\frac{t}{k}.
\]
Since~$K$ is compact, some subsequence converges weakly to a
probability measure~$\nu$. For any~$\varphi\in C(K)$,
\[
 \int_K(P\varphi-\varphi)\,d\nu_k
 =\frac{(P^k\varphi)(x_k)-\varphi(x_k)}{k}
 \longrightarrow0,
\]
since the numerator is bounded by~$2\|\varphi\|_\infty$ in absolute
value. As~$P\varphi$ and~$e$ are continuous, passage to the limit
gives~$\nu P=\nu$ and~$\int_K e\,d\nu\leqslant mt$.

\medskip
\noindent{\bf{Step 2. }}
For a finite Borel measure~$\eta$ on~$K$, define
\[
 (\eta P)(B):=\int_K P(x,B)\,\eta(dx)
 \qquad\text{for every Borel set }B\subseteq K.
\]
We call~$\eta$ \emph{stationary for~$P$} if~$\eta P=\eta$.
If~$\eta$ is a probability measure and~$X_0$ has law~$\eta$,
then~$\eta P$ is the law of~$X_1=H_{U_1}(X_0)$.
Thus~$\eta$ is stationary if and only if~$X_1$ also has law~$\eta$.
In this case, induction gives~$X_j\sim\eta$ for every~$j\geqslant0$.

We now explain the relation between the action of~$P$ on
measures and its action on continuous functions.
For every Borel set~$B\subseteq K$, the definition of~$\eta P$
gives
\begin{align*}
 \int_K\mathbf{1}_B(y)\,(\eta P)(dy)
 &=(\eta P)(B)\\
 &=\int_K P(x,B)\,\eta(dx)\\
 &=\int_K\left(\int_K\mathbf{1}_B(y)\,P(x,dy)\right)\eta(dx).
\end{align*}
By linearity, it follows that
\[
 \int_K s(y)\,(\eta P)(dy)
 =\int_K\left(\int_K s(y)\,P(x,dy)\right)\eta(dx)
\]
for every Borel simple function~$s$ on~$K$.

Now let~$\varphi\in C(K)$. Since~$K$ is compact,
$\varphi$ is bounded, and hence there exists a sequence of
Borel simple functions~$(s_n)$ such that
$\|s_n-\varphi\|_\infty\to0$.
Since~$P(x,\cdot)$ is a probability measure for every~$x\in K$,
we have
\[
 \left|\int_K s_n(y)\,P(x,dy)
       -\int_K\varphi(y)\,P(x,dy)\right|
 \leqslant\|s_n-\varphi\|_\infty
\]
uniformly in~$x\in K$.
Moreover, $(\eta P)(K)=\eta(K)<\infty$.
Thus, passing to the limit in the preceding identity for~$s_n$
and recalling the definition of~$P\varphi$, we obtain
\begin{align*}
 \int_K\varphi\,d(\eta P)
 &=\int_K\left(\int_K\varphi(y)\,P(x,dy)\right)\eta(dx)\\
 &=\int_K(P\varphi)(x)\,\eta(dx)\\
 &=\int_K P\varphi\,d\eta.
\end{align*}

Since continuous functions determine finite Borel measures on~$K$,
stationarity is equivalent to
\[
 \int_K(P\varphi-\varphi)\,d\eta=0
 \qquad\text{for every }\varphi\in C(K).
\]

Let~$\mathcal P(K)$ denote the space of Borel probability measures
on~$K$ with the topology of weak convergence, and put
\[
 \mathcal I_P:=\{\eta\in\mathcal P(K):\eta P=\eta\}.
\]
By Step~1, $\nu\in\mathcal I_P$, so~$\mathcal I_P$ is nonempty.
For each~$\varphi\in C(K)$, the map
$\eta\mapsto\int_K(P\varphi-\varphi)\,d\eta$ is continuous and
affine, since~$P\varphi\in C(K)$. Hence~$\mathcal I_P$ is closed
and convex. As~$K$ is a compact interval, $\mathcal P(K)$ is
compact in the weak topology, and so is~$\mathcal I_P$.

Since~$e\in C(K)$, the continuous affine functional
$\eta\mapsto\int_K e\,d\eta$ attains its minimum on~$\mathcal I_P$,
and the set of minimizers is compact and convex. In particular,
\[
 a:=\min_{\eta\in\mathcal I_P}\int_K e\,d\eta
 \leqslant\int_K e\,d\nu\leqslant mt.
\]

By the Krein-Milman theorem, the compact convex set of minimizers
has an extreme point~$\xi$. If~$\xi$ is a nontrivial convex
combination of two stationary laws, both laws must also attain
the minimum, since integration is linear. Thus~$\xi$ is extreme
among all stationary laws.

Start the chain with $X_0$ distributed according to $\xi$.
Let $T$ denote the left shift on state sequences. Since $\xi P=\xi$,
the shifted chain has the same initial law~$\xi$ and the same
transition kernel~$P$ as the original chain. Thus the law~$\mathbb P_\xi$
of the state sequence is shift invariant. To prove
ergodicity, we must show that every shift-invariant event~$B$ has
probability zero or one.

Fix such an event~$B$ and put
\[
 \mathcal F_j:=\sigma(X_0,\ldots,X_j),\qquad
 \psi(x):=\mathbb P_x(B)\quad(x\in K).
\]
For each~$j\geqslant0$, shift invariance gives~$B=T^{-j}B$ up to
a~$\mathbb P_\xi$-null set. By the Markov property, the conditional
law of~$(X_j,X_{j+1},\ldots)$ given~$\mathcal F_j$ is~$\mathbb P_{X_j}$.
Consequently,
\[
 M_j:=\mathbb E_\xi[\mathbf 1_B\mid\mathcal F_j]
 =\mathbb P_\xi(T^{-j}B\mid\mathcal F_j)
 =\psi(X_j)\qquad\text{almost surely}.
\]

Each~$M_j$ is~$\mathcal F_j$-measurable and takes values in~$[0,1]$.
Moreover, the tower property of conditional expectation gives
\[
 \mathbb E_\xi[M_{j+1}\mid\mathcal F_j]
 =\mathbb E_\xi\!\left[
   \mathbb E_\xi[\mathbf 1_B\mid\mathcal F_{j+1}]
   \,\middle|\,\mathcal F_j\right]
 =M_j.
\]
Thus~$(M_j)$ is a bounded \emph{martingale} with respect to~$(\mathcal F_j)$.
Here the martingale property means that, given the states observed
so far, the expected change in the conditional probability of~$B$
at the next step is zero.

In fact, this martingale is almost surely constant in time.
Conditioning on~$\mathcal F_j$ and using the martingale property,
we obtain
\[
 \mathbb E_\xi[M_jM_{j+1}]
 =\mathbb E_\xi\!\left[M_j\,\mathbb E_\xi[M_{j+1}\mid\mathcal F_j]\right]
 =\mathbb E_\xi[M_j^2].
\]
By stationarity, $M_j=\psi(X_j)$ has the same distribution for
every~$j$. Thus
\[
 \mathbb E_\xi[(M_{j+1}-M_j)^2]
 =\mathbb E_\xi[M_{j+1}^2]-\mathbb E_\xi[M_j^2]=0.
\]
It follows that~$M_{j+1}=M_j$ almost surely for every~$j$.

To identify the common value, note that the $\sigma$-algebras
$\mathcal F_j$ increase to
$\mathcal F_\infty:=\sigma(X_0,X_1,\ldots)$, and~$B\in\mathcal F_\infty$.
By L\'evy's upward theorem,
\[
 M_j\rightarrow
 \mathbb E_\xi[\mathbf 1_B\mid\mathcal F_\infty]
 =\mathbf 1_B\qquad\text{almost surely}.
\]
We conclude that~$\psi(X_0)=\psi(X_1)=\mathbf 1_B$ almost surely.

Let $A:=\{x\in K:\psi(x)=1\}$. Then
$\mathbf 1_A(X_0)=\mathbf 1_A(X_1)=\mathbf 1_B$ almost surely.
Thus, for every Borel set~$D\subseteq K$,
\begin{align*}
 \int_A P(x,D)\,\xi(dx)
 &=\mathbb P_\xi(X_0\in A,\,X_1\in D)\\
 &=\mathbb P_\xi(X_1\in A\cap D)
 =\xi(A\cap D).
\end{align*}
This proves that the restriction~$\xi|_A$ is stationary.
Since~$\xi$ is stationary, so is~$\xi|_{A^c}=\xi-\xi|_A$.
Put~$q:=\mathbb P_\xi(B)=\xi(A)$. If~$0<q<1$, the two stationary
probability measures
\[
 \xi_1:=\frac{\xi|_A}{q},\qquad
 \xi_0:=\frac{\xi|_{A^c}}{1-q}
\]
are distinct, since~$\xi_1(A)=1$ and~$\xi_0(A)=0$.
The decomposition~$\xi=q\xi_1+(1-q)\xi_0$ would then contradict
the extremality of~$\xi$ in~$\mathcal I_P$.
Hence~$\mathbb P_\xi(B)\in\{0,1\}$, proving ergodicity.

The word process is also stationary and ergodic. Indeed,
\[
 f_{U_j}(0)=X_{j-1}-\lambda^m X_j,
\]
and the numbers~$f_u(0)$ for~$|u|=m$ are pairwise distinct.
Thus each~$U_j$ is the same measurable function of the consecutive
states~$(X_{j-1},X_j)$.

\medskip
\noindent{\bf{Step 3. }}
From now on all probabilities and entropies refer to this stationary
chain. Write~$Z=Z_1$ and~$p=\mathbb P_\xi(Z\in E_m)$.
Here we recall that 
\[
E_n=\{x\in I:d_n(x)<2^{nr}\}
\]
Given~$X_0=x$, the entropy of~$U_1$ is~$e(x)$. Given also~$Z=z$,
the word is uniform on a set of size~$d_m(z)$. 

To compare these entropies, fix~$x\in K$. Since the conditional law
of~$Z$ given~$X_0=x$ is uniform on~$V_x$, we have
\[
 p_u(x)=\frac{1}{\ell}\int_{V_x}q_u(z)\,dz
 \qquad (|u|=m),
\]
where~$\ell=|V_x|$. Let~$\varphi(s)=-s\log s$ for~$0<s\leqslant1$
and set~$\varphi(0)=0$. Since~$\varphi$ is concave on~$[0,1]$,
applying Jensen's inequality to each word~$u$ and summing gives
\begin{align*}
 e(x)
 &=\sum_{|u|=m}\varphi\bigl(p_u(x)\bigr)\\
 &\geqslant\frac{1}{\ell}\int_{V_x}
     \sum_{|u|=m}\varphi\bigl(q_u(z)\bigr)\,dz\\
 &=\frac{1}{\ell}\int_{V_x}\mathrm{log}_2 d_m(z)\,dz.
\end{align*}
The last equality holds because exactly~$d_m(z)$ of the probabilities
$q_u(z)$ are nonzero, each equal to~$1/d_m(z)$.

Thus, for each~$x$, the entropy of the averaged distribution is
at least the average of the individual entropies. Integrating
with respect to the law~$\xi$ of~$X_0$ and using
$\int_K e\,d\xi=a\leqslant mt$ from Step~2, we obtain
\begin{align*}
 mt\geqslant a
 &=\int_K e(x)\,\xi(dx)=H(U_1\mid X_0)\\
 &\geqslant\int_K\left(\frac{1}{\ell}\int_{V_x}
     \mathrm{log}_2 d_m(z)\,dz\right)\xi(dx)\\
 &=H(U_1\mid X_0,Z)=\mathbb E_\xi[\mathrm{log}_2 d_m(Z)].
\end{align*}

We have~$d_m(Z)\geqslant2$ almost surely, so~$a\geqslant1$.
Moreover, on~$\{Z\notin E_m\}$ we have~$\log d_m(Z)\geqslant mr$.
As  $p=\mathbb P_\xi(Z\in E_m)$, it follows that
\[
 mt\geqslant a\geqslant(1-p)mr,
 \qquad\text{and hence}\qquad p\geqslant1-\frac{t}{r}>0.
\]
To contradict~\eqref{eq:small}, we need to show that the law
of~$Z$ cannot assign this much mass to a set of arbitrarily
small Lebesgue measure.

\medskip
\noindent{\bf{Step 4. }}
Regard each word of length~$m$ as a single symbol, and let~$h$
be the entropy per symbol of the stationary word process.
Iterating~$X_j=f_{U_{j+1}}(X_{j+1})$ gives
\[
 X_j=f_{U_{j+1}\cdots U_{j+N}}(0)+\lambda^{mN}X_{j+N}.
\]
Since~$X_{j+N}\in K$, letting~$N\to+\infty$ yields
\[
 X_j=X(U_{j+1}U_{j+2}\cdots).
\]

Let~$\mathcal A=\{0,1\}^m$. To code a sequence of words in~$\mathcal A$,
we concatenate the words to form a single binary sequence and then
apply~$X$. Indeed, since~$f_{w_1}\circ\cdots\circ f_{w_N}
=f_{w_1\cdots w_N}$, the coding map~$\Pi_m$ for the similarities
$\{f_u:u\in\mathcal A\}$ is given by
\[
 \Pi_m(w_1,w_2,\ldots)
 =\lim_{N\to\infty}(f_{w_1}\circ\cdots\circ f_{w_N})(0)
 =X(w_1w_2\cdots).
\]
Write~$\mathbf U=(U_1,U_2,\ldots)$ and let~$S$ denote the left shift
on~$\mathcal A^{\mathbb N}$. A single shift removes the entire first
word~$U_1$, so~$S\mathbf U=(U_2,U_3,\ldots)$. Taking~$j=0$ and~$j=1$
in the formula for~$X_j$ above, we obtain, almost surely,
\[
 \Pi_m(\mathbf U)=X(U_1U_2\cdots)=X_0,
 \qquad
 \Pi_m(S\mathbf U)=X(U_2U_3\cdots)=X_1.
\]

Let~$\mathbb L$ be the law of~$\mathbf U$ under~$\mathbb P_\xi$. Thus $\mathbb{L}=\mathbf U_{*} \mathbb P_\xi$. The projection of~$\mathbb L$ under~$\Pi_m$ is the distribution of
the random point~$\Pi_m(\mathbf U)$. Since this point equals~$X_0$
almost surely and the chain starts with law~$\xi$, for every Borel
set~$B\subseteq[0,1]$ we have
\[
 \bigl((\Pi_m)_*\mathbb L\bigr)(B)
 =\mathbb L\bigl(\Pi_m^{-1}(B)\bigr)
 =\mathbb P_\xi\bigl(\Pi_m(\mathbf U)\in B\bigr)
 =\mathbb P_\xi(X_0\in B)
 =\xi(B).
\]
Thus~$(\Pi_m)_*\mathbb L=\xi$.

We now make precise the definition of the entropy~$h$
of the stationary word process. Recall that
$\mathcal A=\{0,1\}^m$, and that~$\mathbb L$ is the
distribution of~$\mathbf U=(U_1,U_2,\ldots)$ on
$\mathcal A^{\mathbb N}$. By Step~2, $\mathbb L$ is
invariant and ergodic under the left shift~$S$.

Let
\[
 \mathcal P_m=\{[u]:u\in\mathcal A\}
\]
be the partition of~$\mathcal A^{\mathbb N}$ according
to the first word. Since the successive inverse images
of~$\mathcal P_m$ under~$S$ generate the Borel
$\sigma$-algebra of~$\mathcal A^{\mathbb N}$, the
partition~$\mathcal P_m$ is a finite generating
partition for~$S$. By the Kolmogorov--Sinai theorem,
the measure-theoretic entropy of~$S$ with respect
to~$\mathbb L$ is given by
\begin{align*}
 h:=\lim_{N\to\infty}\frac1N H(U_1,\ldots,U_N),
\end{align*}
where
\[
 H(U_1,\ldots,U_N)
 =-\sum_{\mathbf w\in\mathcal A^N}
 \mathbb L([\mathbf w])\log_2\mathbb L([\mathbf w]),
\]
with the convention~$0\log_2 0=0$. Here~$[\mathbf w]$
denotes the cylinder determined by the first~$N$ words
of the sequence. The existence of the limit follows
from the subadditivity of the joint entropies and
stationarity. In particular,
\[
 0\leqslant h\leqslant H(U_1)
 \leqslant\log_2\#\mathcal A=m.
\]

We emphasize that one application of~$S$ removes
an entire word of~$m$ binary digits. Consequently,
$h$ is the entropy rate measured in bits per word,
whereas~$h/m$ is the corresponding entropy rate
per binary digit.

In the notation of Jordan and Rapaport
\cite[Theorem~1.1]{JR}, we take their alphabet to
be~$\mathcal A$ and their invariant ergodic measure
to be~$\mathbb L$. Their entropy~$h_\mu$ is precisely
the quantity~$h$ defined above. In the notation of
Feng and Hu~\cite[Theorem~2.2(i)]{FH}, it corresponds
to the classical measure-theoretic entropy
$h(\sigma,m)$, expressed in base~$2$, with their
shift~$\sigma$ and invariant measure~$m$ replaced
by~$S$ and~$\mathbb L$, respectively.

We next show that~$h=H(U_1\mid X_1)$. By the entropy chain rule
in reverse order and stationarity,
\[
 \frac1N H(U_1,\ldots,U_N)
 =\frac1N\sum_{j=1}^N H(U_1\mid U_2,\ldots,U_j),
\]
where the first summand is~$H(U_1)$. The summands decrease to
$H(U_1\mid U_2,U_3,\ldots)$ by martingale convergence of the
conditional probabilities and continuity of entropy on a finite
alphabet. Their averages therefore have the same limit.
The future words determine~$X_1$ by the coding identity above.
Also, given~$X_1$, the choices from step~$2$ onwards are independent
of~$U_1$ by construction. Thus
\begin{align*}
 h&=H(U_1\mid U_2,U_3,\ldots)\\
  &=H(U_1\mid X_1,U_2,U_3,\ldots)
   =H(U_1\mid X_1).
\end{align*}

All the similarities have contraction ratio~$\lambda^m$, so the
Lyapunov exponent in the dimension formula is
$-\log(\lambda^m)=m\chi$. By the definition of projection entropy
and the dimension formula of Feng and Hu~\cite[Definition~2.1
and Theorem~2.8]{FH},
\[
 m\chi\dim_{\mathrm H}\xi
 =H(U_1\mid X_1)-H(U_1\mid X_0)=h-a.
\]
On the other hand, a composition of~$k$ of these similarities
corresponds to a binary word of length~$mk$. The separation
estimate proved above gives~$|f_v(0)-f_w(0)|\geqslant3^{-mk}$
for distinct such words~$v,w$. Thus the system has exponential
separation, and Jordan and Rapaport~\cite[Theorem~1.1]{JR} give
\[
 m\chi\dim_{\mathrm H}\xi=\min\{m\chi,h\}.
\]
Since~$a\geqslant1$, we have~$h-a<h$. The minimum must therefore
be~$m\chi$. Using~$h=H(U_1\mid X_1)\leqslant H(U_1)$, we obtain
\[
 m\chi=h-a\leqslant H(U_1)-H(U_1\mid X_0)=I(X_0;U_1),
\]
where~$I(\,\cdot\,;\,\cdot\,)$ denotes mutual information (in step 5 we will give the detailed definition of mutual information).

\medskip
\noindent{\bf{Step 5. }}
Let~$\gamma$ denote the joint law of~$(X_0,Z)$ on~$K\times I$.
Since~$X_0$ has law~$\xi$ and~$q_x$ is the conditional density
of~$Z$ given~$X_0=x$, we have
\[
 d\gamma(x,z)=q_x(z)\,d\xi(x)\,dz.
\]
The \emph{marginal laws} of~$X_0$ and~$Z$ are the images
of~$\gamma$ under the two coordinate projections. More explicitly,
for all Borel sets~$A\subseteq K$ and~$B\subseteq I$, they are
given by
\begin{align*}
 \gamma_{X_0}(A)
 &:=\gamma(A\times I)=\mathbb P_\xi(X_0\in A)=\xi(A),\\
 \gamma_Z(B)
 &:=\gamma(K\times B)=\mathbb P_\xi(Z\in B)\\
 &=\int_B\left(\int_K q_x(z)\,d\xi(x)\right)dz
 =\int_B q(z)\,dz.
\end{align*}
Their product is the probability measure on~$K\times I$
characterized by
\[
 (\gamma_{X_0}\otimes\gamma_Z)(A\times B)
 =\gamma_{X_0}(A)\,\gamma_Z(B)
 =\xi(A)\int_B q(z)\,dz.
\]
Equivalently,
\[
 d(\gamma_{X_0}\otimes\gamma_Z)(x,z)=q(z)\,d\xi(x)\,dz.
\]

The mutual information of~$X_0$ and~$Z$ is the relative entropy
of their joint law~$\gamma$ with respect to the product
$M:=\gamma_{X_0}\otimes\gamma_Z$ of their marginal laws.
With logarithms to base~$2$, we have by definition
\[
 I(X_0;Z):=D(\gamma\Vert M)
 =\begin{cases}
  \displaystyle\int_{K\times I}
  \mathrm{log}_2\!\left(\frac{d\gamma}{dM}\right)\,d\gamma,
     &\text{if }\gamma\ll M,\\[6pt]
  +\infty, &\text{otherwise}.
 \end{cases}
\]
Here~$\gamma\ll M$ denotes absolute continuity, and
$d\gamma/dM$ is the Radon--Nikodym derivative.

The conditional law of~$U_1$ given~$(X_0,Z)$ depends only on~$Z$.
Thus~$I(X_0;U_1\mid Z)=0$. Applying the chain rule for mutual
information in the two possible orders gives
\begin{align*}
 I(X_0;Z)
 &=I(X_0;Z,U_1)\\
 &=I(X_0;U_1)+I(X_0;Z\mid U_1)
 \geqslant I(X_0;U_1)\geqslant m\chi.
\end{align*}
Recall that~$\ell=\lambda^m/15$. The conditional density of~$Z$
given~$X_0=x$ and its marginal density are, respectively,
\[
 q_x(z)=\frac{\mathbf1_{V_x}(z)}{\ell},
 \qquad q(z)=\int_K q_x(z)\,d\xi(x).
\]

Put~$S=\{z\in I:q(z)>0\}$ and define
\[
 R(x,z)=
 \begin{cases}
  q_x(z)/q(z), & z\in S,\\
  0, & z\notin S.
 \end{cases}
\]
Since
\[
 \gamma\bigl(K\times(I\setminus S)\bigr)
 =\gamma_Z(I\setminus S)
 =\int_{I\setminus S}q(z)\,dz=0,
\]
for every Borel set~$C\subseteq K\times I$ we have
\begin{align*}
 \int_C R\,dM
 &=\int_{C\cap(K\times S)}
   \frac{q_x(z)}{q(z)}\,q(z)\,d\xi(x)\,dz\\
 &=\int_{C\cap(K\times S)}q_x(z)\,d\xi(x)\,dz
 =\gamma(C).
\end{align*}
Thus~$\gamma\ll M$ and~$d\gamma/dM=R$ almost everywhere
with respect to~$M$.

We have~$\mathbb P_\xi(Z\in S)=1$. Moreover, given~$X_0=x$,
the variable~$Z$ is uniform on~$V_x$. Hence~$Z\in V_{X_0}$
and~$q_{X_0}(Z)=1/\ell$ almost surely. In particular,
\[
 \mathrm{log}_2 R(X_0,Z)= \mathrm{log}_2 (1/\ell)-  \mathrm{log}_2 q(Z)
 \qquad\text{almost surely}.
\]
Since~$0\leqslant q\leqslant1/\ell$ and~$t| \mathrm{log}_2  t|$ is bounded
on~$(0,1/\ell]$, it follows from~$|I|=1$ that
\[
 \mathbb E_\xi|  \mathrm{log}_2  q(Z)|
 =\int_S q(z)|  \mathrm{log}_2  q(z)|\,dz<\infty.
\]
Thus~$\log R(X_0,Z)$ is integrable.

Since~$\gamma$ is the law of~$(X_0,Z)$ under~$\mathbb P_\xi$,
integrating~$ \mathrm{log}_2 R$ against~$\gamma$ gives the expectation
of~$ \mathrm{log}_2  R(X_0,Z)$. Consequently, with~$0\,  \mathrm{log}_2 0=0$,
\begin{align*}
 I(X_0;Z)
 &=\int_{K\times I}  \mathrm{log}_2 R(x,z)\,d\gamma(x,z)\\
 &=\mathbb E_\xi\!\left[  \mathrm{log}_2 R(X_0,Z)\right]\\
 &=\mathbb E_\xi\!\left[  \mathrm{log}_2  \frac{q_{X_0}(Z)}{q(Z)}\right]\\
 &= \mathrm{log}_2 (1/\ell)-\int_I q(z)  \mathrm{log}_2 q(z)\,dz\\
 &=m\chi+  \mathrm{log}_2 15-\int_I q(z)  \mathrm{log}_2  q(z)\,dz.
\end{align*}
Comparing this with the lower bound~$m\chi$ yields
\[
 \int_I q(z) \mathrm{log}_2  q(z)\,dz\leqslant  \mathrm{log}_2 15.
\]
This bound is independent of~$m$, even though~$\xi$ and~$q$
may depend on~$m$.

Put~$\delta=|E_m|$. Since~$p=\int_{E_m}q(z)\,dz>0$, we have
$\delta>0$, and by~\eqref{eq:small} we may assume~$\delta<1$.
The averages of~$q$ on~$E_m$ and~$I\setminus E_m$ are
$p/\delta$ and~$(1-p)/(1-\delta)$, respectively.
Applying Jensen's inequality to~$y\mapsto y\mathrm{log}_2 y$ on each set gives
\begin{align*}
 \mathrm{log}_2 15
 &\geqslant\int_I q(z)\mathrm{log}_2 q(z)\,dz\\
 &\geqslant p\,\mathrm{log}_2\frac{p}{\delta}
       +(1-p)\mathrm{log}_2\frac{1-p}{1-\delta}\\
 &\geqslant p\,\mathrm{log}_2\frac1\delta-1,
\end{align*}
where we used $$-p\mathrm{log}_2 p-(1-p)\mathrm{log}_2(1-p)\leqslant1$$ and
$\mathrm{log}_2(1/(1-\delta))\geqslant0$. Combining this with Step~3 gives
\[
 \left(1-\frac tr\right)\mathrm{log}_2\frac1{|E_m|}
 \leqslant1+\mathrm{log}_2 15.
\]
This is impossible as~$m\to\infty$, since~$r>t$ and~$|E_m|\to0$.
Thus the lower estimate holds for arbitrarily large~$n$.
The upper estimate already holds for all sufficiently large~$n$,
so both estimates in~\eqref{eq:counts} hold simultaneously for
arbitrarily large~$n$.

\end{proof}

\section{Proof of main results}\label{sec:both}

In this section we will give the detailed proof of two main results. For more background, see Section 3 in \cite{LiDerivative}.

\subsection{The two sums}
For a binary word~$w$ beginning with~$0$, let~$d\left(w\right)$ be the sum
in~\eqref{eq:D} up to the last one in~$w$, or~$1$ if there is none.
We decompose~$d\left(w1\right) - d\left(w\right)$ according to the last summation variable~$m$,
writing~$a_{m}\left(w\right)$ for the corresponding summand. With the notation
\begin{equation}\label{eq:01}
 S\left(a\right) = \sum_{m \geqslant 3}a_{m}, \qquad
 (T_{0}a)_{m} = \frac{2}{m} a_{m}, \qquad
 (T_{1}a)_{m} = \frac{2}{m}\sum_{j \geqslant m}a_{j}
\end{equation}
for nonnegative sequences~$a = (a_{m})_{m \geqslant 3}$, the recursion reads
\begin{equation}\label{eq:update}
 \begin{aligned}
 d\left(0\right)&=1, & a_{m}(0)&=4/m^{2}, \\
 d\left(wi\right)&=d\left(w\right) + iS(a(w)),& a(wi)&=T_{i} a(w)\qquad (i = 0, 1).
 \end{aligned}
\end{equation}
Indeed, if~$|w| = l$ and the ones occur at $$K_{1}=k_1, \ldots, K_{r}=k_1+\cdots+k_r,$$ then
\begin{equation*}
 a_{m}\left(w\right) = \Big(\frac{2}{m}\Big)^{l + 1-K_{r}}
 \sum_{n_{1} \geqslant \cdots \geqslant n_{r} \geqslant m}\prod_{j = 1}^{r}(2/n_{j})^{k_{j}},
\end{equation*}
where for~$r = 0$ we take~$K_{0} = 0$ and the sum over the empty tuple to be~$1$.
The extra factor on adjoining~$0$ is~$2/m$. On adjoining~$1$ the gap starts afresh and we
must sum over the preceding index~$j\geqslant m$. For example,
\begin{equation*}
 d\left(0101\right)-d\left(010\right)=S\bigl(a(010)\bigr)
 =\sum_{m=3}^{\infty}\left(\frac{2}{m}\right)^{2}
      \sum_{j=m}^{\infty}\left(\frac{2}{j}\right)^{2}.
\end{equation*}

Starting instead with
$d(\varnothing)=0$, $a_m(\varnothing)=\mathbf{1}_{\{m=3\}}/3$ gives
$a_3(w)=\lambda^{|w|}/3$ and~$d(w)=f_w(0)$, the partial sum of~\eqref{eq:X}.

The greatest increase of~$d(w)$ is obtained by adjoining ones,
by~\eqref{eq:update}. Summing over the multiplicities of the indices
following~$m$, as in the calculation of~$D(1/3)$, gives
\begin{equation*}
 M(w)=\lim_{j\to\infty}(d(w1^j)-d(w))
 =\sum_{m\geqslant3}a_m(w)\prod_{l=3}^m\frac l{l-2}
 =\sum_{m\geqslant3}\binom m2a_m(w).
\end{equation*}
Thus~$[d(w),d(w)+M(w)]$ is initially~$[1,+\infty]$ or~$[0,1]$,
respectively.  Writing $S(w)=S(a(w))$,  it is clear that
\begin{equation}\label{eq:tails}
 M(w0)=\sum_{m\geqslant3}(m-1)a_m(w)\geqslant2S(w),\qquad
 M(w)=S(w)+M(w1).
\end{equation}

What is the order of the terms in~$M(w)$ after the first one?
Fix an initial segment~$p$ with five zeros. Then~$a_m(p)=O_p(m^{-6})$
by~\eqref{eq:01}, as a zero increases the exponent by one and a
one preserves it. For~$w$ beginning with~$p$ we may therefore put
$B(w)=\sum_{m=4}^\infty\binom{m}{4}a_m(w)$. On interchanging the
two summations in~$B(w1)$ we get
\begin{equation*}
 B(w0)\leqslant B(w1)=\sum_{j=4}^\infty a_j(w)
 \sum_{m=4}^j \frac{2}{m} \binom{m}4=\frac12 B(w).
\end{equation*}
Here the last equality follows from the fact that 
\[
\sum_{m=4}^j\frac{2}{m}\binom{m}{4}=\frac{1}{2}\binom{j}{4}.
\]

Let~$w$ begin with the fixed prefix~$p$, and put~$n=|w|-|p|$.
We have by~\eqref{eq:update}
\[
 a_3(w0)=\lambda a_3(w), \qquad
 a_3(w1)=\lambda S(w)\geqslant\lambda a_3(w).
\]
For either digit~$i$, we therefore have~$a_3(wi)\geqslant\lambda a_3(w)$
and~$B(wi)\leqslant B(w)/2$. Iterating both bounds along the~$n$
digits following~$p$ gives
\[
 B(w)\leqslant 2^{-n}B(p), \qquad
 a_3(w)\geqslant\lambda^n a_3(p)>0.
\]
Since~$\lambda=2/3$, it follows that
\[
 0\leqslant\frac{B(w)}{a_3(w)}
 \leqslant\frac{B(p)}{a_3(p)}
          \left(\frac34\right)^n\rightarrow0
\]
uniformly over all words~$w$ beginning with~$p$.

For~$m\geqslant4$ we have
\[
 1\leqslant\binom{m}{2}
 =\frac{12}{(m-2)(m-3)}\binom{m}{4}
 \leqslant6\binom{m}{4}.
\]
The terms with~$m=3$ in~$S(w)$, $M(w0)$ and~$M(w)$ are respectively
$a_3(w)$, $2a_3(w)$ and~$3a_3(w)$. Multiplying the above inequalities
by~$a_m(w)\geqslant0$ and summing over~$m\geqslant4$, we obtain
by~\eqref{eq:tails}
\begin{align*}
 0\leqslant S(w)-a_3(w)
 &\leqslant M(w0)-2a_3(w)\\
 &\leqslant M(w)-3a_3(w)
 \leqslant6B(w)=o(a_3(w)).
\end{align*}
Thus~$S(w)\sim a_3(w)$, $M(w0)\sim2a_3(w)$ and~$M(w)\sim3a_3(w)$.
By the second identity in~\eqref{eq:tails},
\[
 M(w1)=M(w)-S(w)=(2+o(1))a_3(w).
\]
Consequently, for~$i=0,1$,
\[
 \frac{M(wi)}{M(w)}
 =\frac{2+o(1)}{3+o(1)}\rightarrow\frac23=\lambda
\]
uniformly as $|w|\to+\infty$ among words beginning with~$p$.

Finally, fix $q$ with $\lambda<q<1$. By uniform convergence, there
exists $N\geqslant|p|$ such that $M(wi)\leqslant qM(w)$ for both
digits whenever $w$ begins with $p$ and $|w|\geqslant N$.
Let $C$ be the maximum of $M(u)$ over the finitely many words $u$
of length $N$ beginning with $p$. Iterating from the prefix
of length $N$ gives
\[
 0\leqslant M(w)\leqslant Cq^{|w|-N}\rightarrow0
\]
uniformly over all such extensions of~$p$.

\subsection{The remainders}
Suppose we want~\eqref{eq:D} to equal~$v>1$, resp.,~\eqref{eq:X}
to equal~$0<v<1$. If we have already written down~$w$, what is
left to be expanded? Put, for~$M(w)<+\infty$,
\begin{equation*}
 z_w=\frac{v-d(w)}{M(w)},\qquad
 z_{wi}=\frac{M(w)}{M(wi)}z_w-i\frac{S(w)}{M(wi)}.
\end{equation*}
In the second formula the two quotients are~$3/2$ and~$1/2$
for~\eqref{eq:X} and tend to~$3/2$ and~$1/2$ for~\eqref{eq:D}.
Now take~$n$ as in~Lemma~\ref{lem:counts}. Since~$H_i(x)=(3x-i)/2$,
by composition we have for~$|w|$ sufficiently large, $w$ beginning
with~$p$,
\begin{equation*}
 |z_{wu}-H_u(z_w)|<1/30\quad\text{if}\quad |u|=n,\quad0\leqslant z_w\leqslant1.
\end{equation*}
For an expansion giving~$v$, both~$z_w$ and~$z_{wu}$ belong
to~$[0,1]$. Thus~$H_u(z_w)\in L$, which leaves at most~$2^{nb}$
possibilities for~$u$ by~\eqref{eq:counts}. For fixed~$w$ this
gives a covering by~$2^{knb}$ intervals of length~$2^{-|w|-kn}$
for each~$k\geqslant1$. Taking the countable union over~$w$ gives
the upper bound~$b$, since strings with fewer than five zeros form
a countable set.

How do we get started for the lower bound? Take successively the
largest digit~$i$ for which~$d(wi)<v$.

The digits cannot end in an infinite string of zeros.
Indeed, suppose that after some finite prefix~$w$ the greedy
rule always selects~$0$. By~\eqref{eq:update}, adjoining zeros
does not change the partial sum, so that
\[
 d(w0^j)=d(w)<v\qquad\text{for all }j\geqslant0.
\]
Moreover, iterating the relation~$a_m(w0)=(2/m)a_m(w)$ gives
\[
 0\leqslant S(w0^j)
 =\sum_{m\geqslant3}\left(\frac{2}{m}\right)^j a_m(w)
 \leqslant\left(\frac23\right)^j S(w)
 \longrightarrow0
 \qquad\text{as }j\to\infty.
\]
Since~$v-d(w)>0$ is fixed, we have~$S(w0^j)<v-d(w)$
for all sufficiently large~$j$. Consequently, by~\eqref{eq:update},
\[
 d(w0^j1)=d(w0^j)+S(w0^j)
 =d(w)+S(w0^j)<v.
\]
Thus the greedy rule must select~$1$ after~$w0^j$ for such~$j$,
contrary to our assumption.

Nor can they end in ones. Indeed, the all-ones continuation
exceeds~$v$ at the outset. Now suppose that the greedy rule
selects~$0$ after~$w$. Since~$0$ is the largest digit~$i$ for
which~$d(wi)<v$, we have by~\eqref{eq:update}
\[
 d(w)=d(w0)<v\leqslant d(w1)=d(w)+S(w).
\]
Thus~$0<v-d(w)\leqslant S(w)$. Moreover, by~\eqref{eq:tails},
\[
 M(w0)=\sum_{m\geqslant3}(m-1)a_m(w)
 \geqslant 2\sum_{m\geqslant3}a_m(w)=2S(w),
\]
since~$m-1\geqslant2$ and~$a_m(w)\geqslant0$ for all~$m\geqslant3$.
Combining these estimates gives
\begin{align*}
 d(w0)+M(w0)
 &\geqslant d(w)+2S(w)\\
 &\geqslant d(w)+2\bigl(v-d(w)\bigr)\\
 &=2v-d(w)=v+\bigl(v-d(w)\bigr)>v.
\end{align*}
Since~$d(w01^j)\to d(w0)+M(w0)$ as~$j\to\infty$, a sufficiently
long run of ones after~$w0$ would make the partial sum exceed~$v$.

Since the greedy sequence is not eventually constant, it has
arbitrarily long prefixes of the form~$w01$. Let~$p$ be the prefix
ending at the fifth zero, and fix any such prefix~$w01$ with
$|w|\geqslant |p|$. Then~$w$ begins with~$p$, so the estimates
above give~$0<M(w0)<+\infty$.

Since the greedy rule selects~$0$ after~$w$, we must have
$d(w1)\geqslant v$, for otherwise it would select~$1$.
The subsequent choice of~$1$ after~$w0$ implies~$d(w01)<v$.
Thus, by~\eqref{eq:update} and the identity~$d(w0)=d(w)$,
\[
 d(w0)+S(w0)=d(w01)<v\leqslant d(w1)=d(w0)+S(w).
\]
Subtracting~$d(w0)$, dividing by~$M(w0)$, and using
$M(w0)\geqslant 2S(w)$ from~\eqref{eq:tails}, we obtain
\begin{equation*}
 \frac{S(w0)}{M(w0)}
 < z_{w0}=\frac{v-d(w0)}{M(w0)}
 \leqslant\frac{S(w)}{M(w0)}
 \leqslant\frac12.
\end{equation*}
The left member tends to~$1/3$, whence~$z_{w0}\in K$.

With $0<t<s<b$ and $n$ as above, choose a greedy prefix~$w01$
so long that~$w_*=w0$ satisfies~$z_{w_*}\in K$ and the estimate
\[
 |z_{au}-H_u(z_a)|<\frac1{30}
\]
holds for every extension~$a$ of~$w_*$ (including~$w_*$ itself)
with~$z_a\in[0,1]$ and every word~$u$ of length~$n$.
This is possible by the uniformity of the estimate for words
beginning with~$p$.

For each such~$a$ with~$z_a\in K$, put
\[
 \mathcal A(a)=\{u\in\{0,1\}^n:H_u(z_a)\in J\}.
\]
By~\eqref{eq:counts},
$\#\mathcal A(a)=T^n\mathbf{1}_J(z_a)\geqslant 2^{nt}$.
Since~$J+[-1/30,1/30]=K$, we have~$z_{au}\in K$ for every
$u\in\mathcal A(a)$. We may therefore define successive generations
of words by
\[
 \mathcal W_0=\{w_*\},\qquad
 \mathcal W_{k+1}=\{au:a\in\mathcal W_k,\ u\in\mathcal A(a)\}.
\]
Inductively, every word in~$\mathcal W_k$ has remainder in~$K$
and at least~$2^{nt}$ extensions in~$\mathcal W_{k+1}$.

Write~$[a]$ for the cylinder of sequences beginning with~$a$.
Let~$m=|w_*|$ and consider the compact set
\[
 \Omega=\bigcap_{k\geqslant0}\ \bigcup_{a\in\mathcal W_k}[a].
\]
For~$\omega\in\Omega$, let~$a_k\in\mathcal W_k$ be its prefix
of length~$m+kn$.
Since~$z_{a_k}\in K$, we have
\[
 0< v-d(a_k)=z_{a_k}M(a_k)
 \leqslant \frac{14}{15}M(a_k)\rightarrow0.
\]
The partial sums are nondecreasing, so the full sum along~$\omega$
equals~$v$. If the tail after some~$a_k$ consisted entirely of zeros
or entirely of ones, this sum would be~$d(a_k)$ or~$d(a_k)+M(a_k)$,
respectively. Either case contradicts~$0<z_{a_k}<1$.
Thus~$\pi(\omega)$ is non-dyadic. In the case of~\eqref{eq:X} we
obtain~$\pi(\Omega)\subseteq E_v$. In the case of~\eqref{eq:D} the
initial digit is~$0$, so~$0<\pi(\omega)<1/2$ and
$\Phi'(\pi(\omega))=D(\pi(\omega))=v$.

Give~$[w_*]$ mass~$1$. For each~$a\in\mathcal W_k$, divide the
mass of~$[a]$ equally among the cylinders~$[au]$ with
$u\in\mathcal A(a)$, assigning zero mass to all other extensions.
The resulting distributions on prefixes of lengths~$m+kn$ are
consistent, since the masses of the extensions sum to that of their
prefix. By the Kolmogorov extension theorem they determine a Borel
probability measure~$\mu$ on~$\Sigma$ with~$\mu(\Omega)=1$.
Since each extension receives at most~$2^{-nt}$ times the mass of
its prefix, we have~$\mu([a])\leqslant 2^{-knt}$ for
every~$a\in\mathcal W_k$.
If~$|c|=\ell\geqslant m$ and~$[c]$ meets~$\Omega$, then~$c$ begins
with a unique word in~$\mathcal W_k$, where
$k=\lfloor(\ell-m)/n\rfloor$. Hence
\[
 \mu([c])\leqslant 2^{-knt}
 \leqslant C2^{-\ell t},\qquad C=2^{(m+n)t}.
\]
The last bound also holds when~$\ell<m$ or~$[c]\cap\Omega=\varnothing$.

Let~$\nu=\pi_*\mu$. For any interval~$U$ with~$0<|U|\leqslant1$,
choose~$\ell\geqslant0$ so that~$2^{-\ell-1}<|U|\leqslant2^{-\ell}$.
As observed after Theorem~\ref{thm:model}, at most three images
of cylinders of length~$\ell$ meet~$U$. It follows that
\[
 \nu(U)\leqslant 3C2^{-\ell t}\leqslant 3\cdot 2^t C|U|^t.
\]
Since~$\nu(\pi(\Omega))=1$, the mass distribution principle gives
$\dim_{\mathrm H}\pi(\Omega)\geqslant t$.

Combining this with the upper bound proved above, we obtain
$t\leqslant\dim_{\mathrm H}E_v\leqslant b$ for~$0<v<1$.
For~$v>1$, the ordinary derivative, whenever it exists, agrees
with the right derivative, so
\[
 t\leqslant
 \dim_{\mathrm H}\{y\in(0,\tfrac12):\Phi'(y)=v\}
 \leqslant\dim_{\mathrm H}F_v\leqslant b.
\]
Letting~$t\uparrow s$ and~$b\downarrow s$ shows that all these
dimensions equal~$s=\log_2(4/3)$.

Finally, fix~$y\in(0,\tfrac12)$, using the terminating binary
expansion when~$y$ is dyadic. The first~$1$ occurs at position
$K_1=k_1$, and there are infinitely many zeros. Let~$p_y$ be the
prefix ending at the fifth zero. The term with~$j=1$ and~$n_1=3$
in~\eqref{eq:D} and the tail bound after~$p_y$ give
\[
 1<1+(2/3)^{k_1}\leqslant D(y)
 \leqslant d(p_y)+M(p_y)<+\infty.
\]
Since~$F_v$ is nonempty for every~$v>1$, the range of~$D$ is
exactly~$(1,+\infty)$. \qed

\section*{Acknowledgements}
The first author is  supported  by the National Natural Science Foundation of China (Grant No. 12571009) and the Natural Science Foundation of Hunan Province, China (Grant No. 2026JJ40003).     ChatGPT Astra 6.3 is used as an auxiliary tool for this research.  All mathematical statements and proofs  are verified by the authors.

\end{document}